\documentclass[12pt,reqno]{amsart}
\usepackage{xcolor}
\usepackage{iftex}
\usepackage{tikz}
\usetikzlibrary{arrows.meta}
\ifPDFTeX
\usepackage[utf8]{inputenc}
\fi
\usepackage[T1]{fontenc}
\usepackage{amsmath,amssymb,amsthm,mathtools}
\usepackage[shortlabels]{enumitem}
\usepackage[margin=1.05in]{geometry}
\usepackage{tikz}
\usetikzlibrary{positioning}
\usepackage[hidelinks]{hyperref}
\usepackage[normalem]{ulem}
\usepackage{comment}
\allowdisplaybreaks
\numberwithin{equation}{section}

\theoremstyle{plain}
\newtheorem{thm}{Theorem}[section]
\newtheorem{lem}[thm]{Lemma}
\newtheorem{prop}[thm]{Proposition}

\newtheorem{rem}[thm]{Remark}

\DeclareMathOperator{\Lip}{Lip}

\newcommand{\E}{\mathbb E}

\newcommand{\Z}{\mathbb Z}
\newcommand{\kk}{\kappa}
\newcommand{\eg}{\gamma}

\newcommand{\abs}[1]{\lvert #1\rvert}
\newcommand{\floor}[1]{\lfloor #1\rfloor}

\title{A sharp curvature threshold for degree bounds in graphs of bounded Euler genus}
\author{}
\date{}

\author{Shuliang Bai}
\address{Beijing Institute of Mathematical Sciences and Applications,
Beijing, China}
\email{baishuliang@bimsa.cn}
\author{Shiping Liu}
\address{School of Mathematical Sciences, University of Science and Technology of China}
\email{spliu@ustc.edu.cn}
\author{Xing Peng}
\address{School of Mathematical Sciences, Anhui University}
\email{X2Peng@ahu.edu.cn}
\date{}

\begin{document}

\begin{abstract}
Lu and Wang proved that planar graphs with minimum degree
at least three and positive Lin-Lu-Yau curvature have
maximum degree at most $17$.
Motivated by this result, we investigate how far the
curvature lower bound can be relaxed while still forcing
bounded maximum degree for graphs of bounded Euler genus.

We show that $-1/3$ is the sharp curvature threshold for this boundedness phenomenon.
Consider graphs of Euler genus at most $\gamma$ and minimum degree at least three. If the curvature is bounded below by $-1/3+\eta/3$, where $0<\eta\le1$, we obtain a maximum-degree bound
of order $\gamma+\eta^{-1}$. This order of growth is optimal. Moreover, when $\gamma\eta\to\infty$, our upper bound has leading term $2\gamma$, and the coefficient $2$ is asymptotically sharp.


In the planar case, we determine the exact maximum-degree
bound $\lfloor15/\eta\rfloor$ for $0<\eta\le1/800$.
We also establish a local structure theorem for high-degree
vertices at the critical curvature.
Our proofs combine local curvature estimates,
Euler-type edge bounds, and random star contractions.
\end{abstract}
\maketitle
\baselineskip 18pt


\section{Introduction}

Discrete notions of Ricci curvature provide a way to study the interplay between local geometry and global structure of graphs. Among them, Ollivier's Ricci curvature~\cite{Ollivier}
is based on optimal transport and has led to various
structural results in graph theory.
Let $G$ be a simple locally finite graph.
For a vertex $x$ of positive degree and $0\le\alpha<1$,
let $\mu_x^\alpha$ be the probability measure assigning
mass $\alpha$ to $x$ and mass $(1-\alpha)/d_G(x)$ to each of its neighbours. For an edge $xy$, the Ollivier Ricci curvature with idleness $\alpha$ is defined by
\[
  \kappa_\alpha(x,y)
  =1-W_1(\mu_x^\alpha,\mu_y^\alpha),
\]
where $W_1$ denotes the $1$-Wasserstein distance with
respect to the graph distance.

Lin, Lu and Yau~\cite{LLY} introduced the curvature of an edge $xy$ as 
\[
  \kappa(x,y)
  =\lim_{\alpha\uparrow1}
    \frac{\kappa_\alpha(x,y)}{1-\alpha}.
\]
Throughout this paper, we work with this Lin-Lu-Yau
curvature. Bourne et al.~\cite{Bourne} showed that $\kappa_p(x,y)=(1-p)\kappa(x,y)$ for any $p\in [1/2,1]$, see also~\cite{LiuYang}. We recall its variational characterization
in Section~\ref{subsec:curvature}.

The relationship between discrete Ricci curvature and the
combinatorial structure of graphs has been studied from
several perspectives.
Jost and Liu~\cite{JL} investigated the relationship between
Ollivier Ricci curvature and local clustering coefficients.
Cushing et al.~\cite{CKKLMP} studied rigidity phenomena
associated with the discrete Bonnet--Myers inequality.
Bai, Lu and Yau~\cite{BLY} classified Ricci-flat graphs
with maximum degree at most four.
Chen, Liu and You~\cite{CLY} established quantitative
relationships between Lin-Lu-Yau curvature and
vertex and edge connectivity.
These results illustrate how curvature conditions can
impose strong restrictions on the combinatorial
structure of graphs.

For graphs with additional structural restrictions,
Lu and Wang~\cite{LW} proved that a planar graph
with minimum degree at least three and positive
Lin-Lu-Yau curvature is finite and has maximum
degree at most $17$.
Chen, Lin, Liu and You~\cite{CLLY} classified
generalized Halin graphs with positive
Lin-Lu-Yau curvature.

More recently, Bai, Liu, and Song~\cite{BLS} obtained sharp maximum-degree
bounds for positively Lin-Lu-Yau curved $K_{2,t}$-minor-free
graphs with minimum degree at least two for $t\ge4$,
as well as explicit bounds on their order.
Song~\cite{Song} established quantitative bounds
on the maximum degree and order of positively
curved $K_t$-minor-free graphs. Esperet and Semaan~\cite{ES}
established finiteness results for positively curved
connected graphs excluding a fixed complete bipartite minor
under suitable minimum-degree assumptions.

Lu~\cite{Lu} further investigated the exclusion
of topological cliques and improved the degree
bounds for graphs excluding a fixed clique minor.

These results focus on graphs with positive curvature.
A natural question is whether a uniform lower
curvature bound, which may be negative, still forces
bounded maximum degree in graphs of bounded Euler genus.
The present paper answers this question by determining
the sharp curvature threshold and the quantitative
dependence of the maximum degree on both the Euler
genus and the curvature lower bound.

In terms of other notions of curvature, curvature conditions
have also been used to control the size and structure of
graphs embedded in surfaces.
For combinatorial curvature, DeVos and Mohar~\cite{DM}
proved Higuchi's finiteness conjecture.
In the planar case with minimum degree at least three,
Ghidelli~\cite{Ghidelli} established the sharp upper bound
of $208$ vertices, apart from prisms and antiprisms.
Akama, Hua, Su and Zhang~\cite{AHSZ} classified surface
tessellations with positive Forman curvature or positive
corner curvature.

Unlike combinatorial curvature and corner curvature,
the Lin-Lu-Yau curvature considered here is defined
on the underlying graph without choosing an embedding.
Sharp curvature thresholds have also appeared in the
study of graph topology.
For example, Bai, Li and Yau~\cite{BLYHomology}
determined a sharp Lin-Lu-Yau curvature threshold
for the vanishing of the first GLMY path homology.

In the present paper, we investigate a different
interaction between curvature and topology:
how a lower bound on Lin-Lu-Yau curvature,
together with a bound on the Euler genus,
constrains the maximum degree of a graph.
The planar case corresponds to Euler genus zero;
the definitions and counting facts needed below
are given in Section~\ref{subsec:surface}.
We keep the Euler genus as a separate parameter,
rather than absorbing it into the constants,
so that we can distinguish the respective contributions
of the genus and the curvature lower bound.

Throughout the paper, graphs are simple, locally finite, undirected, and unweighted. 
The Euler genus $\mathrm{eg}(G)$ of a finite graph $G$ is the minimum Euler genus of a surface in which $G$ can be embedded.
For an infinite graph, we say that its Euler genus
is at most $\eg$ means that every finite subgraph embeds in a surface of
Euler genus at most $\eg$. This convention suffices because every
topological argument below concerns a finite subgraph or a finite minor
model. An orientable surface of genus $g$ has Euler genus $2g$; a
nonorientable surface with $k$ crosscaps has Euler genus $k$.
We write $\kk(x,y)=\kk_G(x,y)$ for the Lin-Lu-Yau curvature of an
edge $xy$, which is  computed with degrees and distances in $G$.
Throughout, $\eg$ is a nonnegative integer.

The following conclusion is our first result. 
\begin{thm}\label{thm:threshold}
Fix an integer $\eg\ge0$ and a real number $c$. The class of finite
connected graphs of Euler genus at most $\eg$, minimum degree at
least three, and $\kk(x,y)\ge c$ on every edge has uniformly bounded
maximum degree if and only if $c>-1/3$.
However, at $c=-1/3$, there are planar examples of arbitrarily large maximum
degree with $\kk(x,y)>-1/3$ on every edge.
\end{thm}

The degree bound in this statement may depend on $\eg$ and $c$.
The last assertion shows that a strict inequality on each edge alone does not guarantee a uniform degree bound. The counterexamples are books of $K_4$'s: identify the same edge in
$m$ copies of $K_4$ to obtain the planar graph $B_m=K_2+(mK_2)$,  see
Figure~\ref{fig:book}.
As computed in Section~\ref{sec:examples},
\[\delta(B_m)=3,\qquad \Delta(B_m)=2m+1,\qquad \min_{e\in E(B_m)}\kk(e)=-\frac13+\frac5{2m+1}>-\frac13.\]
Thus the degrees are unbounded across this family, although every
individual edge has curvature strictly greater than $-1/3$. 
So a common positive gap between the curvature and $-1/3$ needed over the whole class of graphs.

To measure that gap, let $0<\eta\le1$ and write the
curvature lower bound as
\begin{equation}\label{eq:hypcurv}
    \kk(x,y)\ge-\frac{1-\eta}{3}
    \qquad\text{for every }xy\in E(G).
\end{equation}
Define
\[
F(\eg,\eta):=\sup\bigl\{
\Delta(G): G\text{ finite and connected},\
\mathrm{eg}(G)\le\eg,\ \delta(G)\ge3,\
G\text{ satisfies~\eqref{eq:hypcurv}}
\bigr\}.
\]

For planar extremal value near the threshold, we have the following result:
\begin{thm}\label{thm:planar}
For $0<\eta\le1/800$,
\begin{equation*}
                         F(0,\eta)=\floor{15/\eta}.
\end{equation*}
The same upper bound holds for every locally finite planar
graph with minimum degree at least three
satisfying~\eqref{eq:hypcurv}.
\end{thm}

The bound is attained by books for odd maximum degrees.
For even maximum degrees, we use two suitably chosen books
with one central vertex identified.
These constructions are given in Sections~\ref{sec:examples}
and~\ref{sec:planar}.

For general surfaces, the degree bound has order
$\eg+\eta^{-1}$. We also determine the leading coefficient
of the genus term.

\begin{thm}
\label{thm:main}\label{thm:sharp}
Let $\eg\ge0$ be an integer and let $0<\eta\le1$.
Every locally finite graph $G$ of Euler genus at most $\eg$,
with $\delta(G)\ge3$ and satisfying~\eqref{eq:hypcurv}, obeys
\[\Delta(G)< \min\left\{ 8\eg+\frac{330}{\eta},\, 2\eg+74\sqrt{\frac{\eg}{\eta}}+\frac{2704}{\eta} \right\}.\]
Moreover,
\[F(\eg,\eta)=\Theta(\eg+\eta^{-1}),\]
with absolute implicit constants, and
\[\frac{F(\eg,\eta)}{\eg}\longrightarrow2 \qquad\text{whenever }\eg\eta\longrightarrow\infty.\]
\end{thm}

The books show why the reciprocal-gap term is necessary.
Complete bipartite graphs show that the leading genus
coefficient cannot be smaller than $2$, even under positive
curvature. The other numerical constants in the displayed
surface bound have not been optimized.

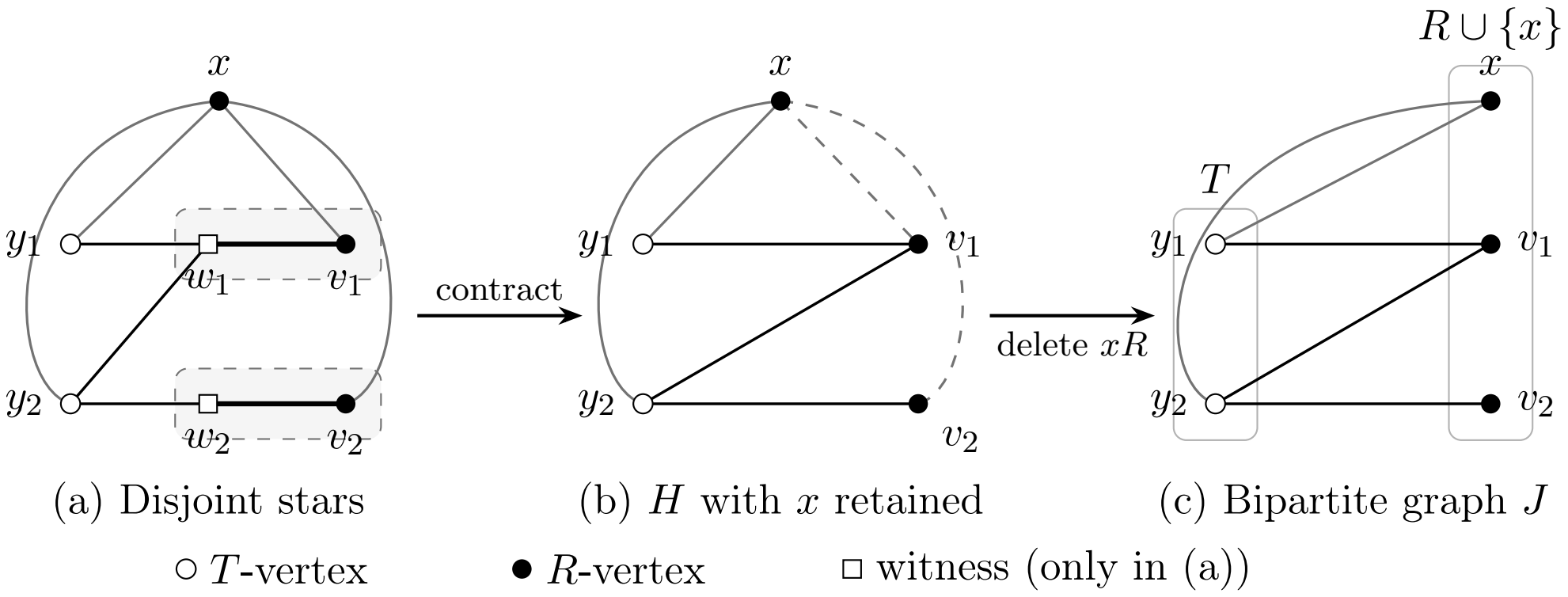
\begin{figure}[htbp]
\centering
\begin{tikzpicture}[x=1cm,y=1cm,font=\small,scale=0.92,transform shape,
  source/.style={circle,draw,fill=white,inner sep=0pt,minimum size=5pt},
  centre/.style={circle,fill=black,inner sep=0pt,minimum size=5pt},
  xnode/.style={circle,fill=black,inner sep=0pt,minimum size=5pt,
                double,double distance=1.2pt},
  witness/.style={rectangle,draw,fill=white,inner sep=0pt,minimum size=4.6pt},
  edge/.style={line width=.65pt},apexedge/.style={black!55,line width=.6pt},
  branch/.style={draw=black!55,dashed,rounded corners=3pt,fill=black!4},
  action/.style={-{Stealth[length=2mm]},line width=.8pt}]
  \begin{scope}
    \coordinate (a-x) at (1.35,3.1);
    \coordinate (a-y1) at (0,1.8);  \coordinate (a-y2) at (0,.35);
    \coordinate (a-w1) at (1.25,1.8); \coordinate (a-w2) at (1.25,.35);
    \coordinate (a-v1) at (2.5,1.8);  \coordinate (a-v2) at (2.5,.35);
    \draw[branch] (.95,1.48) rectangle (2.82,2.12);
    \draw[branch] (.95,.03) rectangle (2.82,.67);
    \draw[apexedge] (a-x)--(a-y1) (a-x)--(a-v1);
    \draw[apexedge] (a-x) .. controls (-.7,2.9) and (-.65,.55) .. (a-y2);
    \draw[apexedge] (a-x) .. controls (3.2,2.9) and (3.15,.55) .. (a-v2);
    \draw[edge] (a-y1)--(a-w1) (a-y2)--(a-w1) (a-y2)--(a-w2);
    \draw[very thick] (a-w1)--(a-v1) (a-w2)--(a-v2);
    \node[centre,label=above:$x$] at (a-x) {};
    \node[source,label=left:$y_1$] at (a-y1) {};
    \node[source,label=left:$y_2$] at (a-y2) {};
    \node[witness,label=below:$w_1$] at (a-w1) {};
    \node[witness,label=below:$w_2$] at (a-w2) {};
    \node[centre,label=below:$v_1$] at (a-v1) {};
    \node[centre,label=below:$v_2$] at (a-v2) {};
    \node at (1.25,-.55) {(a) Disjoint stars};
  \end{scope}
  \draw[action] (3.15,1.15)--(4.65,1.15);
  \node[font=\scriptsize,above] at (3.9,1.15) {contract};
  \begin{scope}[xshift=5.2cm]
    \coordinate (b-x) at (1.25,3.1);  \coordinate (b-y1) at (0,1.8);
    \coordinate (b-y2) at (0,.35);
    \coordinate (b-v1) at (2.5,1.8);  \coordinate (b-v2) at (2.5,.35);
    \draw[apexedge] (b-x)--(b-y1) (b-x) .. controls (-.7,2.9) and (-.65,.55) .. (b-y2);
    \draw[apexedge,dashed] (b-x)--(b-v1) (b-x) .. controls (3.2,2.9) and (3.15,.55) .. (b-v2);
    \draw[edge] (b-y1)--(b-v1) (b-y2)--(b-v1) (b-y2)--(b-v2);
    \node[centre,label=above:$x$] at (b-x) {};
    \node[source,label=left:$y_1$] at (b-y1) {};
    \node[source,label=left:$y_2$] at (b-y2) {};
    \node[centre,label=right:$v_1$] at (b-v1) {};
    \node[centre,label=below right:$v_2$] at (b-v2) {};
    \node at (1.25,-.55) {(b) $H$ with $x$ retained};
  \end{scope}
  \draw[action] (8.35,1.15)--(9.85,1.15);
  \node[font=\scriptsize,below,align=center] at (9.1,1.15) {delete $xR$};
  \begin{scope}[xshift=10.4cm]
    \coordinate (c-x) at (2.5,3.1);  \coordinate (c-y1) at (0,1.8);
    \coordinate (c-y2) at (0,.35);
    \coordinate (c-v1) at (2.5,1.8);  \coordinate (c-v2) at (2.5,.35);
    \draw[black!30,rounded corners=3pt] (-.38,.02) rectangle (.38,2.12);
    \draw[black!30,rounded corners=3pt] (2.12,.02) rectangle (2.88,3.42);
    \draw[apexedge] (c-x)--(c-y1) (c-x) .. controls (-.65,3.0) and (-.65,.55) .. (c-y2);
    \draw[edge] (c-y1)--(c-v1) (c-y2)--(c-v1) (c-y2)--(c-v2);
    \node[xnode,label=above:$x$] at (c-x) {};
    \node[source,label=left:$y_1$] at (c-y1) {};
    \node[source,label=left:$y_2$] at (c-y2) {};
    \node[centre,label=right:$v_1$] at (c-v1) {};
    \node[centre,label=right:$v_2$] at (c-v2) {};
    \node[above] at (0,2.12) {$T$};
    \node[above] at (2.5,3.42) {$R\cup\{x\}$};
    \node at (1.25,-.55) {(c) Bipartite graph $J$};
  \end{scope}
  \node[source] at (1.05,-1.15) {};
  \node[right=2pt] at (1.05,-1.15) {$T$-vertex};
  \node[centre] at (4.1,-1.15) {};
  \node[right=2pt] at (4.1,-1.15) {$R$-vertex};
  \node[witness] at (7.1,-1.15) {};
  \node[right=2pt] at (7.1,-1.15) {witness (only in (a))};
\end{tikzpicture}
\caption{Random star contractions and the Euler count. In (a), each
witness lies outside $A$ and has a unique neighbour in $R$; the boxed
branch sets are disjoint and the thick edges are contracted. An edge
between $y\in T$ and $v\in R$ in (b) records the ordered pair $(y,v)$.
Deleting the dashed edges $xR$ yields the bipartite graph $J$ in (c),
with $e(J)=e(H)+|T|$. In (c), $x$ belongs to the side $R\cup\{x\}$ and
is drawn with a double ring to distinguish it from $v_1,v_2$. Only
retained edges are shown; this is a schematic, not a specified surface
embedding.}
\label{fig:random-contraction}
\end{figure}

The proof compares two restrictions on the neighbourhood of a
high-degree vertex $x$. The curvature lower bound forces many
pairs of vertices in $N(x)$ to have suitable common neighbours.
The surface topology limits how many such pairs can occur.
Following the neighbourhood-counting approach
of~\cite{LW,Song}, we first separate the vertices with many
neighbours in $N(x)$. A random colouring and contractions of
disjoint stars then turn the remaining pairs into edges of a
bipartite minor. Keeping $x$ adjacent to every branch set gives
the Euler count needed to bound these edges.
Figure~\ref{fig:random-contraction} illustrates this step.

At the critical curvature $-1/3$, we also establish
a local structure theorem: for fixed Euler genus,
all but a bounded number of neighbours of a
sufficiently high-degree vertex have degree three
and exactly one high-incidence neighbour.
For planar graphs, a further analysis of the degree-three
neighbours gives
\[\kk(x,y)\le-\frac13+\frac{5}{d(x)}\]
for all but a bounded number of neighbours of a sufficiently
high-degree vertex $x$. Comparing this estimate
with~\eqref{eq:hypcurv} gives $d(x)\le15/\eta$.
The book constructions then show that the resulting integer
bound is attained.

The degree argument is local. To bound $d_G(x)$, it only uses
the Euler genus of the radius-two ball around $x$, the degrees
of its neighbours, and the curvatures of the edges incident
with $x$. We state this local version in
Section~\ref{sec:proof}.

Section~\ref{sec:lemmas} contains the local curvature and
surface-counting lemmas.
Sections~\ref{sec:proof} and~\ref{sec:examples} prove the
surface bounds and establish their sharpness.
Section~\ref{sec:endpoint} describes high-degree neighbourhoods
at the critical curvature, and Section~\ref{sec:planar}
proves the exact planar bound.

\section{Surface counting and local curvature}\label{sec:lemmas}

For a graph $G$, write $V(G)$ and $E(G)$ for its vertex and edge
sets, and put $e(G)=|E(G)|$ when $G$ is finite.
For a vertex $v\in V(G)$, let $N_G(v)=\{u\in V(G):uv\in E(G)\},
 N_G[v]=N_G(v)\cup\{v\},
 d_G(v)=|N_G(v)|.$
We omit the subscript when the ambient graph is clear. We write
$\delta(G)=\inf_{v\in V(G)}d_G(v),$ and $\Delta(G)=\sup_{v\in V(G)}d_G(v).$
Although $G$ is locally finite, $\Delta(G)$ may initially be infinite.

For $S\subseteq V(G)$, the induced subgraph $G[S]$ has vertex set
$S$ and contains precisely the edges of $G$ with both endpoints
in $S$. For $A,S\subseteq V(G)$, put $d_A(v)=|N_G(v)\cap A|,\Gamma(S)=\bigcup_{u\in S}N_G(u).$
Thus $\Gamma(S)$ may meet $S$.

For vertices $u,v$ in the same connected component,
$d_G(u,v)$ denotes the length of a shortest $u$--$v$ path.
For an integer $r\ge0$, let $B_r(x)=\{v:d_G(x,v)\le r\},$ and  $H_x=G[B_2(x)],$
where the ball is taken in the component containing $x$.

\subsection{Surface edge bounds and contractions}\label{subsec:surface}

We say a graph embeds in a surface if its vertices can be placed at distinct
points and each edge drawn as a simple arc joining its endpoints,
with arc interiors disjoint from all vertices and other edge arcs.
For a fixed embedding, a \emph{face} is a connected component of
the surface after the drawn vertices and edges have been removed.
For example, a triangle drawn on the sphere has two faces, one on
each side of the cycle. The same triangle can be drawn around a
handle of the torus; its complement is then a single open annulus,
not a disc. An embedding is called \emph{cellular} if every face is
homeomorphic to an open disc. We use Euler's formula only after
passing to such an embedding.

All surfaces in this paper are compact, connected, and without boundary. The \emph{Euler genus} of such a surface $S$
is $2-\chi(S)$, where $\chi$ is its Euler characteristic.
For background on graphs embedded in surfaces and Euler genus,
we refer to Mohar and Thomassen~\cite{MoharThomassen2001}.

The fixed upper bound on Euler genus is what matters in our estimates.
We use two elementary consequences of Euler's formula. If a finite
simple graph with $n\ge3$ vertices and $e$ edges embeds in a surface
of Euler genus at most $\eg$, then
\begin{equation}\label{eq:eulerbounds}
 e\le3n-6+3\eg,
 \qquad e\le2n-4+2\eg\quad\text{if the graph is bipartite}.
\end{equation}

The smaller coefficient in the bipartite bound comes from the absence of odd face-boundary walks: their lengths are at least four rather than three. There is one point to check before applying Euler's
formula. The complementary regions of an arbitrary embedding need not be discs. First join any components by additional edges drawn in the surface. In the bipartite case, reverse the bipartition in a
component when needed. Then thicken each vertex of the resulting connected graph to a small disc and each edge to a narrow band joining its endpoint discs. The boundary of this thickened region is
a union of circles. Glue a disc to each boundary circle. The graph now has a \emph{cellular} embedding (each face is a disc) in a closed
surface of Euler genus $\eg'\le\eg$. Indeed, a complementary component with $b$ boundary circles has Euler characteristic at most $b$; replacing it by $b$ discs cannot decrease the Euler characteristic of the whole surface.

Write $e'$ for the enlarged edge count and $f$ for the number of faces. Euler's formula gives $n-e'+f=2-\eg'$. A face length is the
length of its boundary \emph{walk}, with edge sides counted according to their occurrences; it need not be the length of a cycle. For example, a bridge occurs twice in one boundary walk. Since the graph
is simple and connected with $n\ge3$, each face-boundary walk has length at least three, or at least four in the bipartite case. Thus
$3f\le2e'$ or $4f\le2e'$, respectively. Substitution and $e\le e'$ give~\eqref{eq:eulerbounds}. For forests, the bounds also follow directly from $e\le n-1$.

A graph $J$ is a minor of a graph $G$ if it can be obtained from a subgraph of $G$ by contracting edges and deleting any resulting loops and
parallel edges.  Equivalently, each vertex of $J$ is assigned a finite connected \emph{branch set} in the original graph. These branch sets are pairwise vertex-disjoint, and every edge of $J$ corresponds to an edge joining the two associated branch sets. Contracting a spanning tree within each branch set and deleting unnecessary edges then yields $J$.
To contract an edge in an embedding, shrink its drawn curve together with its endpoints to a point inside a small neighbourhood of that
curve. No new crossings are created, so edge deletion and contraction preserve embeddability in the same surface. Consequently every finite
minor has the same Euler-genus upper bound.
We delete loops and keep only one edge from each parallel class before applying~\eqref{eq:eulerbounds}. Only the embedding is used after contraction; curvature is always estimated in the original graph.

For an infinite locally finite graph, ``Euler genus at most $\eg$'' means that each finite subgraph embeds in a surface of Euler genus at
most $\eg$; these surfaces need not be chosen consistently. Local finiteness makes $B_2(x)$ finite, and all minor models used below are
finite. Thus we need only this finite-subgraph convention, not an embedding of the entire infinite graph. The only topological inputs
in the general degree bound are~\eqref{eq:eulerbounds} and preservation of embeddability under contraction. The planar classification in Section~\ref{sec:planar}
also uses that $K_{3,3}$ is nonplanar. A complete bipartite genus formula is needed only for the sharpness construction in Section~\ref{sec:examples}.

We will keep one vertex $x$ outside all branch sets. When each retained branch set meets $N(x)$, the vertex $x$ remains adjacent to every vertex of the contracted graph. This gives the following useful version of the bipartite bound.

\begin{lem}\label{lem:apex}
Let $H$ be a finite bipartite graph with parts $P,Q$.
Add a new vertex adjacent to every vertex of $H$, suppose that the resulting graph has Euler genus at most $\eg$. Then
\begin{equation*}
 e(H)\le\abs P+2\abs Q+2\eg.
\end{equation*}
\end{lem}


\begin{proof}
Delete the edges from the new vertex $x$ to $Q$.
The remaining graph is bipartite with parts $P$ and
$Q\cup\{x\}$ and has $e(H)+|P|$ edges.

If it has at least three vertices, the bipartite Euler
inequality gives
\[
e(H)+|P|
\le 2(|P|+|Q|+1)-4+2\gamma,
\]
which implies the desired bound.

Otherwise, $|P|+|Q|\le1$, so $H$ has no edges and
the assertion is immediate.
\end{proof}

The graph obtained by adding $x$ to $H$ need not be bipartite.
The deletion in the proof makes its bipartition
$P,\,Q\cup\{x\}$. This explains the unequal coefficients of
$\abs P$ and $\abs Q$: the Euler count includes $\abs P$ edges
incident with $x$, which are then subtracted. In
Lemma~\ref{lem:random}, the retained singletons and star centers
lie in $N(x)$, so this extra vertex is available after contraction.

\subsection{A local curvature inequality}\label{subsec:curvature}
A function $f:V(G)\to\mathbb R$ is $1$-Lipschitz if
$|f(u)-f(v)|\le1$ for every $uv\in E(G)$.
Equivalently, $|f(u)-f(v)|\le d_G(u,v)$ whenever $u,v$ lie in the same connected component. We denote the set of these functions by $\Lip_1(G)$. The notation $\mathbb Z^{V(G)}$ means the set of integer-valued functions on $V(G)$.

Let $\mu,\nu$ be finitely supported probability measures on a connected component $C$ of $G$. A coupling of $\mu$ and $\nu$ is a nonnegative function
$\pi:V(C)\times V(C)\to[0,\infty)$ satisfying
\[\sum_{v\in V(C)}\pi(u,v)=\mu(u), \qquad \sum_{u\in V(C)}\pi(u,v)=\nu(v).\]
Write $\Pi(\mu,\nu)$ for the set of all such couplings.
The Wasserstein distance with graph distance as transport cost is
\[W_1(\mu,\nu) =\min_{\pi\in\Pi(\mu,\nu)} \sum_{u,v\in V(C)}d_G(u,v)\pi(u,v).\]

For a vertex $v$ of positive degree and $0\le\alpha<1$, define
the $\alpha$-lazy random walk measure by
\[\mu_v^\alpha(u)= \begin{cases} \alpha, & u=v,\\[2pt] (1-\alpha)/d_G(v), & u\in N_G(v),\\[2pt] 0, & \text{otherwise}. \end{cases}\]
For an edge $xy$, its Lin-Lu-Yau curvature is
\[\kk(x,y) =\lim_{\alpha\uparrow1} \frac{1-W_1(\mu_x^\alpha,\mu_y^\alpha)}{1-\alpha}.\]
Here the endpoints are adjacent, so $d_G(x,y)=1$.

We use the normalized Laplacian with the generator sign convention:
\[Lf(v)=\frac{1}{d_G(v)} \sum_{u\in N_G(v)}\bigl(f(u)-f(v)\bigr).\]
The limit-free formula and integer reduction of M\"unch and
Wojciechowski~\cite[Theorem 2.1 and Corollary 2.2]{MW} give
\begin{equation}\label{eq:variational}
 \kk(x,y)=\min_{\substack{f\in\Lip_1(G)\cap\Z^{V(G)}\\f(x)=0,\ f(y)=1}}
                         \bigl(Lf(x)-Lf(y)\bigr).
\end{equation}

For $y\in N_G(x)$, the degrees of both endpoints are
unchanged in $H_x=G[B_2(x)]$.
For any $u\in N_G[x]$ and $v\in N_G[y]$, a walk
of length at most three joining $u$ and $v$ is
available in $H_x$ via $x$ and $y$.
Moreover, if $d_G(u,v)\le2$, every shortest
$u$-$v$ path lies in $B_2(x)$, since any intermediate
vertex is adjacent to $u\in N_G[x]$.
Consequently, $d_{H_x}(u,v)=d_G(u,v).$
Thus, $\kk_{H_x}(x,y)=\kk_{G}(x,y).$

We adapt the proof of Lu and Wang's local inequality
\cite[Lemma 3]{LW}, retaining the curvature term so that
the estimate also applies when the curvature is negative.
\begin{lem}\label{lem:curv}
Let $xy\in E(G)$, set $A=N(x)$, $D=d(x)$, and $c_y=d_A(y)$.
For every nonempty $S\subseteq N(y)\setminus\{x\}$,
\begin{equation*}
 \abs{\Gamma(S)\cap A}\ge
 \frac{D\abs S}{d(y)}-\abs{S\cap A}-1-c_y+D\kk(x,y).
\end{equation*}
\end{lem}

\begin{proof}
Let $B=A\setminus\bigl(\Gamma(S)\cup N(y)\bigr)$.
Define $f$ to be $1$ on $S\cup\{y\}$, $-1$ on $B$, and $0$ elsewhere.
The indicated sets are disjoint: $S\subseteq N(y)$, and
$y\in\Gamma(S)$ because $S$ is nonempty. There is no edge between $B$
and $S\cup\{y\}$. Hence $f$ is $1$-Lipschitz and has $f(x)=0$, $f(y)=1$.
Computing on formula~\eqref{eq:variational} gives
\[\kk(x,y)\le \frac{\abs{S\cap A}+1-\abs B}{D}+\frac{d(y)-\abs S}{d(y)}.\]
Substitute $\abs B\ge D-\abs{\Gamma(S)\cap A}-c_y$ and rearrange the inequality, we get the result. 
\end{proof}

\subsection{High-incidence vertices}

Fix a vertex $x$, put $A=N(x)$ and $D=\abs A\ge3$, and let $h>2$.
First, we  collect the vertices other than $x$ that have at least $h$
neighbours in $A$. Among the rest of neighbours of $x$, we then
select those with at most one neighbour in this collection. Denote the
two sets by $U$ and $Z$, respectively:
Define
\begin{equation}\label{eq:UZ}
 \begin{split}
 U&=\{z\in V(G)\setminus\{x\}:d_A(z)\ge h\},\\
 Z&=\{y\in A\setminus U:\abs{N(y)\cap U}\le1\}.
 \end{split}
\end{equation}
Both sets are finite by local finiteness.

\begin{lem}\label{lem:high}
If $H_x=G[B_2(x)]$ has Euler genus at most $\eg$, then
\begin{align}
 \sum_{y\in A}d_A(y)&\le4D+6\eg,\label{eq:sumc}\\
 \abs U&\le\frac{4D+6\eg}{h}+\frac{D -2 +2\eg}{h-2},\label{eq:U}\\
 \abs Z&\ge D-3\abs U-2\eg.\label{eq:Z}
\end{align}
In particular, if $h\ge20$, then
\begin{equation}\label{eq:U20}
                       \abs U\le\frac{46D+74\eg}{9h}.
\end{equation}
\end{lem}

\begin{proof}
The graph induced by $A\cup\{x\}$ has $D+1$ vertices and
$D+e(G[A])$ edges. By formula \eqref{eq:eulerbounds},
$D+e(G[A])\le3(D+1)-6+3\eg$, so $e(G[A])\le2D-3+3\eg$. 
Then 
$\sum_{y\in A}d_A(y)=2e(G[A])\le4D-6+6\eg$, \eqref{eq:sumc} is proved.

By definition of $U$, every vertex $y\in U\cap A$ has $d_A(y)\ge h$.
Consequently,
\[h\times \abs{U\cap A}\le\sum_{y\in U\cap A}d_A(y)
\le\sum_{y\in A}d_A(y)\le4D+6\eg.\]

Put $U_1=U\setminus A$. Keep the edges between $A$ and
$U_1\cup\{x\}$. This is a simple bipartite graph with at least
$h\abs{U_1}+D$ edges. The Euler inequality in formula \eqref{eq:eulerbounds} gives \[h\abs{U_1}+D\le2(\abs{U_1}+D+1)-4+2\eg,\]
thus,  $(h-2)\abs{U_1}\le D-2+2\eg$. Together with the bound on
$U\cap A$, we have $\abs U=\abs {U\setminus A}+ \abs{U\cap A} \le \frac{D-2+2\eg}{h-2} +\frac{4D+6\eg}{h}$,  this proves~\eqref{eq:U}.

Let $W=(A\setminus U)\setminus Z$. If $W$ is nonempty, every vertex
of $W$ has at least two neighbours in $U$ and is also adjacent to $x$.
The bipartite graph between $W$ and $U\cup\{x\}$ therefore has at
least $3\abs W$ edges. Since $\abs U\ge2$ in this case, the Euler
inequality applies and gives
\[3\abs W\le2(\abs W+\abs U+1)-4+2\eg, \qquad \abs W\le2\abs U+2\eg.\]
The last inequality also holds when $W$ is empty. 
Since the sets
$U\cap A$, $W$, and $Z$ partition $A$, so we have
\[\abs Z=D-\abs{U\cap A}-\abs W
\ge D-\abs U-(2\abs U+2\eg)
=D-3\abs U-2\eg.\]

Finally, if $h\ge20$, then $h/(h-2)\le10/9$. Dropping the $-2$ term
from the numerator of the second term of~\eqref{eq:U} gives
\[\abs U\le\frac{4D+6\eg}{h}+\frac{10(D+2\eg)}{9h}
=\frac{46D+74\eg}{9h},\]
which is~\eqref{eq:U20}.
\end{proof}

\subsection{A random contraction bound}

\begin{lem}\label{lem:random}
Let $G$ be locally finite, let $A=N(x)$ with $D=\abs A>0$, and
suppose that $H_x=G[B_2(x)]$ has Euler genus at most $\eg$.
Let $Z\subseteq A$ and $h>0$. Suppose
\[\mathcal P\subseteq \{(y,v):y\in Z,\ v\in A\setminus\{y\}\}\]
is a collection of ordered pairs such that each pair has a common
neighbour $w\ne x$ satisfying $d_A(w)<h$. Then
\[\abs{\mathcal P} <\exp(1)\left(\frac32h\abs Z+9D+9\eg(h+1)\right).\]
\end{lem}

\begin{proof}
If $\mathcal P$ is empty, there is nothing to prove.
Otherwise,  fix one witness $w=w(y,v)$ for each pair before making
any random choices, and let $W$ be the set of these witnesses.
Every witness has at least two neighbours in $A$, so $h>2$.
Set $p=1/(h+1)$ and  colour the vertices of $A$ independently.
For each vertex in  $Z$, choose $R$ with probability $p$. 
If $R$  is not chosen, choose $T$ and $I$ in a $1:2$ ratio.  Thus the
probabilities of $R,T,I$, respectively, are
$p,\qquad \frac{1-p}{3},\qquad \frac{2(1-p)}{3}.$
For each vertex of $A\setminus Z$, the
probabilities of $R,T,I$ are $p,0,1-p$. Here only vertices in $Z$ can serve as the first endpoint $y$ of an
ordered pair, and $y$ must be coloured $T$ for the pair to be
possibly captured. Therefore only vertices in $Z$ need a chance to
become $T$; vertices outside $Z$ do not need such a chance.

We call a witness $w$ \emph{eligible} if: $w\notin A$; or
if  $w\in A$ and $w$ is coloured $I$.
In other words, a witness outside $A$ is automatically eligible;
a witness in $A$ is eligible exactly when it belongs to $I$.

For each $v\in R$, define $$
B_v=\{v\}\cup\{w\in W:\text{$w$ is eligible and }N(w)\cap R=\{v\}\}.$$
Thus the vertices of $R$ are the centers of the sets $B_v$;
the vertices of $T$ will be retained as singletons;
a vertex of $I$ may enter some $B_v$ as a witness,
but it is neither a center nor a retained singleton.
Each $B_v$ contains a spanning star centered at $v$.
No eligible witness lies in $R\cup T$, and the unique-neighbour
condition assigns each eligible witness to at most one center.
Consequently the sets $B_v$ are pairwise disjoint and avoid
$T\cup\{x\}$. This is what allows all the star edges to be
contracted at once. A center with no assigned witness is simply
retained as a singleton.

Contract these stars, retain the singleton vertices of $T$,
and keep only edges between the two classes, replacing parallel
edges by single edges. We call the resulting simple bipartite graph
$H$, and name each contracted vertex by its center in $R$.

We also retain $x$. Each branch set contains its center $v\in A$, and each retained singleton lies in $A$, so $x$ is adjacent to every vertex of $H$. Every witness belongs to $B_2(x)$; thus this graph with $x$ retained is a minor of $H_x$.

To apply the bipartite Euler bound, delete the edges from $x$ to $R$. The graph $J$ that remains has parts $T$ and
$R\cup\{x\}$, with
\[
e(J)=e(H)+|T|,\qquad |V(J)|=|T|+|R|+1.
\]
This is the construction in Lemma~\ref{lem:apex}, and it gives
\[
e(H)\le |T|+2|R|+2\eg.
\]
The coefficient of $|T|$ is one because the Euler count for
$J$ includes the additional $|T|$ edges from $x$ to $T$.

Only vertices of $Z$ can receive $T$, and every vertex of $A$
receives $R$ with probability $p$. Hence
\[
\mathbb E|T|=\frac{(1-p)|Z|}{3},\qquad
\mathbb E|R|=pD.
\]
Taking expectations, we obtain
\begin{equation}\label{eq:upperE}
\mathbb E e(H)
\le
\frac{1-p}{3}|Z|+2pD+2\eg.
\end{equation}

Fix $(y,v)\in\mathcal P$, and its chosen witness $w$.
We call the pair captured when the following conditions all hold:
$y\in T$; $v\in R$; $w$ is eligible;
and  every vertex of $(N(w)\cap A)\setminus\{y,v\}$ avoids $R$.
Then $w\in B_v$, and the edge $yw$ becomes an edge of $H$
between the singleton $y$ and the vertex named $v$.
Such an edge determines the ordered pair: its endpoint in $T$
determines $y$, and its endpoint in $R$ determines $v$.
Thus distinct captured ordered pairs give distinct edges of $H$,
even though several original edges may merge during contraction.
Fixing one witness for each pair ensures that we count pairs,
not the different paths that may represent the same pair.

The colour probabilities are chosen for this capture event.
Every first endpoint $y$ lies in $Z$, so only vertices of $Z$ need
a chance to join $T$. The second endpoint $v$ may lie anywhere in
$A$, so every vertex of $A$ receives $R$ with probability $p$.
A witness in $A$ must receive $I$; its probability of doing so is
at least $2(1-p)/3$, while a witness outside $A$ is automatically
eligible. Hence the eligibility probability has the uniform lower
bound $2(1-p)/3$.

Write $k=d_A(w)<h$. The vertices $y,v,w$ are distinct,
so the capture conditions concern distinct vertices.
The first two factors below are the probabilities that $y\in T$
and $v\in R$. The third is a uniform lower bound for eligibility
of $w$. Since $y,v\in N(w)\cap A$, the other $k-2$ vertices in
this set must avoid $R$, each with probability $1-p$.
These colour choices are independent. The probability of capture
is therefore at least
\[
\frac{1-p}{3}\,p\,\frac{2(1-p)}{3}(1-p)^{k-2}
=
\frac{2p}{9}(1-p)^k
\ge
\frac{2p}{9}(1-p)^h
=:\beta.
\]
The choice $p=1/(h+1)$ maximizes $p(1-p)^h$, the factor appearing in this uniform lower bound.

Let $C$ be the number of captured pairs. The preceding injection
gives $C\le e(H)$ for every colouring. By linearity of expectation,
\[
\beta|\mathcal P|\le\mathbb E C\le\mathbb E e(H).
\]
Note that no independence between the capture events for different pairs
is needed. Combine this inequality with~\eqref{eq:upperE} gives
\[
|\mathcal P|
\le
(1-p)^{-h}
\left(
\frac{3(1-p)}{2p}|Z|+9D+\frac{9\eg}{p}
\right)
=
\left(1+\frac1h\right)^h
\left(
\frac32h|Z|+9D+9\eg(h+1)
\right).
\]
Since
\[
\left(1+\frac1h\right)^h<\exp(1),
\]
the result follows.

\end{proof}

\begin{rem}
Only topology, not curvature, is used after the contractions.
The argument makes no claim that curvature is preserved under taking
minors. All selected witnesses and all branch sets are finite.
The equality of incident curvatures between $G$ and $H_x$, noted
in Section~\ref{subsec:curvature}, does not extend to the contracted
graph $H$.
\end{rem}


\section{Proof of the degree bound}\label{sec:proof}

In this section, we first give a local form of the conclusion; applying it once at each vertex yields the global bound stated above.

\begin{prop}\label{thm:local}
Let $G$ be a simple locally finite graph, let $x\in V(G)$, and suppose
that $H_x$ has Euler genus at most $\eg$. If every $y\in N_G(x)$ has
$d_G(y)\ge3$ and
\[\kk_G(x,y)\ge-\frac{1-\eta}{3} \qquad(0<\eta\le1),\]
then
\[d_G(x)<\min\left\{8\eg+\frac{330}{\eta},\, 2\eg+74\sqrt{\frac{\eg}{\eta}}+\frac{2704}{\eta}\right\}.\]
\end{prop}

Note that curvature condition is not imposed on edges not incident with $x$,
and  genus condition is not imposed outside $B_2(x)$.

\subsection{A comparison with a free cutoff}

Fix $x$ and write $A=N(x)$ and $D=d(x)\ge3$. Assume that
$H_x$ has Euler genus at most $\eg$, that every neighbour of $x$
has degree at least three, and that the incident curvatures satisfy
$\kk(x,y)\ge-(1-\eta)/3$, where $0\le\eta\le1$.
For any $h\ge20$, define $U,Z$ by~\eqref{eq:UZ}.

\begin{lem}\label{lem:freecutoff}
Under these assumptions,
\begin{equation}\label{eq:freecutoff}
 \left[\eta D-\left(2+\frac32e\right)h\right]\abs Z
 <(22+9e)D+(24+9e)\eg+9e\eg h.
\end{equation}
\end{lem}

\begin{proof}
Put $\tau=(1-\eta)/3$.
For $y\in Z$, write $c_y=d_A(y)$ and define
\[R_y=N(y)\setminus(U\cup\{x\}),\qquad C_y=\bigl(\Gamma(R_y)\cap A\bigr)\setminus\{y\}.\]
There is at most one neighbour of $y$ in $U$. Hence
$\abs{R_y}\ge d(y)-2\ge1$.
Choose $z\in R_y$ and apply Lemma~\ref{lem:curv} with $S=\{z\}$.
As $z\notin U\cup\{x\}$, we have $d_A(z)<h$, and therefore
\begin{equation*}
                         \frac{D}{d(y)}<h+c_y+2+\tau D.
\end{equation*}
Apply Lemma~\ref{lem:curv} again, this time with $S=R_y$.
Since $y\in\Gamma(R_y)\cap A$, and $\abs{R_y\cap A}\le c_y$, we obtain
\begin{align*}
 \abs{C_y}
 &\ge\frac{D\abs{R_y}}{d(y)}-\abs{R_y\cap A}-2-c_y-\tau D\\
 &\ge D-\frac{2D}{d(y)}-2c_y-2-\tau D\\
 &>D-2h-4c_y-6-3\tau D\\
 &=\eta D-2h-4c_y-6.
\end{align*}
Let $M=\sum_{y\in Z}\abs{C_y}$. Using~\eqref{eq:sumc} and $\abs Z\le D$,
we find
\begin{equation}\label{eq:Mlower}
                       M>(\eta D-2h)\abs Z-22D-24\eg.
\end{equation}
If $Z$ is empty, this strict inequality still holds because $D>0$.

For each ordered pair $(y,v)$ with $y\in Z$ and $v\in C_y$, choose
a vertex $w\in R_y\cap N(v)$. Then $w$ is a common neighbour of
$y,v$, it is not $x$, and $d_A(w)<h$.
Lemma~\ref{lem:random} applies to these $M$ ordered pairs and yields
\begin{equation}\label{eq:Mupper}
 M<e\left(\frac32h\abs Z+9D+9\eg(h+1)\right).
\end{equation}
Comparing~\eqref{eq:Mlower} and~\eqref{eq:Mupper} proves the claim.
\end{proof}

The coefficient $1+3\kk(x,y)$ explains the threshold in this argument.
For $y\in Z$, at most two neighbours are removed in forming $R_y$:
the vertex $x$ and at most one vertex of $U$. The singleton use of
Lemma~\ref{lem:curv} bounds each resulting $D/d(y)$ term, and its
second use contributes one further curvature term. Before substituting
$\kk\ge-(1-\eta)/3$, the bound is
\[\abs{C_y}>D\bigl(1+3\kk(x,y)\bigr)-2h-4c_y-6.\]
At curvature $-1/3$ the leading term vanishes. The books in the next
section show that this is the actual threshold.

\subsection{A uniform two-parameter bound}

\begin{proof}[Proof of the first bound in Proposition~\ref{thm:local}]
Suppose that $D=d_G(x)$ satisfies
\begin{equation}\label{eq:Dlarge}
                         D\ge8\eg+\frac{330}{\eta}.
\end{equation}
Set $h=\eta D/12>20$ and define $U,Z$ by~\eqref{eq:UZ}.
Since $\eg/D\le1/8$, Lemma~\ref{lem:high} gives
\begin{equation*}
 \abs U\le\frac{46D+74\eg}{9h}
       =\frac{12}{9\eta}\left(46+\frac{74\eg}{D}\right)
       \le\frac{221}{3\eta}.
\end{equation*}
Consequently
\begin{equation}\label{eq:Zexplicit}
           \abs Z\ge D-\frac{221}{\eta}-2\eg
                    \ge6\eg+\frac{109}{\eta}.
\end{equation}
Substitute $h=\eta D/12$ in~\eqref{eq:freecutoff} and divide by $D$:
\begin{equation}\label{eq:contradict}
 \left(\frac56-\frac e8\right)\eta\abs Z
 <22+9e+(24+9e)\frac{\eg}{D}+\frac{3e}{4}\eg\eta.
\end{equation}
The numerical contradiction has a fixed positive margin. Indeed,
$e<11/4$ implies $5/6-e/8>47/96$.
By~\eqref{eq:Zexplicit}, the left-hand side of~\eqref{eq:contradict}
is greater than
\[\frac{47}{16}\eg\eta+\frac{5123}{96}.\]
Using $\eg/D\le1/8$, its right-hand side is less than
\[22+\frac{99}{4}+\frac{24+99/4}{8}+\frac{33}{16}\eg\eta =\frac{1691}{32}+\frac{33}{16}\eg\eta.\]
The former exceeds the latter by
$\frac78\eg\eta+\frac{25}{48}>0$, a contradiction.
Thus no vertex satisfies~\eqref{eq:Dlarge}.
\end{proof}

\subsection{The leading genus coefficient}

\begin{proof}[Proof of the second bound in Proposition~\ref{thm:local}]
Write $D=d_G(x)$. If $D\le2\eg$ or $\eta D<400$, the asserted bound
is immediate. We may therefore assume
\[D>2\eg,\qquad \eta D\ge400.\]
Set $h=\sqrt{\eta D}\ge20$ and define $U,Z$ by~\eqref{eq:UZ}.
Lemma~\ref{lem:high} and $\eg<D/2$ give
\begin{equation}\label{eq:Ubalanced}
                    3\abs U\le\frac{83D}{3h}.
\end{equation}
Since $e<11/4$ and $h\ge20$,
\[1-\frac{2+3e/2}{h}>1-\frac{49}{8h} \ge\frac{111}{160}>\frac23.\]
Using $h^2=\eta D$ in~\eqref{eq:freecutoff}, then dividing by $D$,
we obtain
\[\frac23\eta\abs Z <22+9e+(24+9e)\frac{\eg}{D}+9e\frac{\eg h}{D} <\frac{569+99h}{8}.\]
It follows that
\begin{equation}\label{eq:Zbalanced}
 \abs Z<\frac{3(569+99h)}{16\eta}
          \le\frac{7647h}{320\eta},
\end{equation}
where the last inequality again uses $h\ge20$.
By~\eqref{eq:Z},~\eqref{eq:Ubalanced}, and~\eqref{eq:Zbalanced},
\begin{equation*}
 \begin{split}
 D-2\eg&\le3\abs U+\abs Z\\
       &<\left(\frac{83}{3}+\frac{7647}{320}\right)
                      \sqrt{\frac D\eta}
        <52\sqrt{\frac D\eta}.
 \end{split}
\end{equation*}
Solving this quadratic inequality in $\sqrt D$ gives
\[\sqrt D<\frac{26}{\sqrt\eta} +\sqrt{2\eg+\frac{676}{\eta}}.\]
After squaring, and using $\sqrt{a+b}\le\sqrt a+\sqrt b$,
\[D<2\eg+\frac{2704}{\eta}+52\sqrt{\frac{2\eg}{\eta}} \le2\eg+74\sqrt{\frac{\eg}{\eta}}+\frac{2704}{\eta}.\]
This proves the second bound. All estimates concern $H_x$ and the
ambient curvatures of edges incident with $x$, so no global genus or
curvature assumption has been added.
\end{proof}

Applying Proposition~\ref{thm:local} at every vertex gives the degree
bound in Theorem~\ref{thm:main}, since each $H_x$ inherits the genus
bound. The uniform strict inequality also holds for the supremum of
the integer degrees; 
Since all vertex degrees are integers, a pointwise bound
$d_G(v)<C$ gives
\[\Delta(G)\le \lceil C\rceil-1<C.\]
Thus the same strict bound holds for the maximum degree.

\section{Sharpness and the critical examples}\label{sec:examples}

\subsection{The planar obstruction at \texorpdfstring{$-1/3$}{-1/3}}

Let $B_m=K_2+(mK_2)$, where $+$ denotes the join and $mK_2$ is a
disjoint union of $m$ edges. Denote the two vertices of the first
$K_2$ by $a,b$, and the remaining edges by $u_iv_i$ for $1\le i\le m$.
Put $D=2m+1$.

\begin{figure}[ht]
\centering
\begin{tikzpicture}[scale=.95,every node/.style={font=\small}]
  \begin{scope}
    \coordinate (a) at (-2,0);
    \coordinate (b) at (1.8,0);
    \draw[very thick] (a)--(b);
    \foreach \j in {1,...,6}{
      \coordinate (p\j) at (-.1,{.48*\j});
      \draw[thin] (a)--(p\j)--(b);
      \fill (p\j) circle (1.8pt);
    }
    \foreach \j/\k in {1/2,3/4,5/6}{\draw[thick] (p\j)--(p\k);}
    \fill (a) circle (2.5pt) node[below left] {$a$};
    \fill (b) circle (2.5pt) node[below right] {$b$};
    \node at (-.1,-.72) {(a) $B_3$};
  \end{scope}
  \begin{scope}[xshift=5.4cm]
    \coordinate (x) at (0,0);
    \coordinate (u1) at (-2,0);
    \coordinate (u2) at (2,0);
    \draw[very thick] (u1)--(x)--(u2);
    \foreach \j in {1,...,6}{
      \coordinate (q\j) at (-1,{.48*\j});
      \draw[thin] (u1)--(q\j)--(x);
      \fill (q\j) circle (1.8pt);
    }
    \foreach \j in {1,...,6}{
      \coordinate (r\j) at (1,{.48*\j});
      \draw[thin] (x)--(r\j)--(u2);
      \fill (r\j) circle (1.8pt);
    }
    \draw[thick] (q1)--(q2) (q3)--(q4) (q5)--(q6)
                 (r1)--(r2) (r3)--(r4) (r5)--(r6);
    \fill (u1) circle (2.5pt) node[below left] {$u_1$};
    \fill (u2) circle (2.5pt) node[below right] {$u_2$};
    \fill (x) circle (3pt) node[below] {$x$};
    \draw (x) circle (5pt);
    \node at (0,-.72) {(b) $C_{3,3}$};
  \end{scope}
\end{tikzpicture}
\caption{A book and a one-vertex union of two books. Thick horizontal
edges are the common edges of the $K_4$ pages; the small paired
vertices have degree three. In the right panel the circled vertex
$x$ is the point of identification. Only the displayed graph edges
are drawn.}
\label{fig:book}
\end{figure}
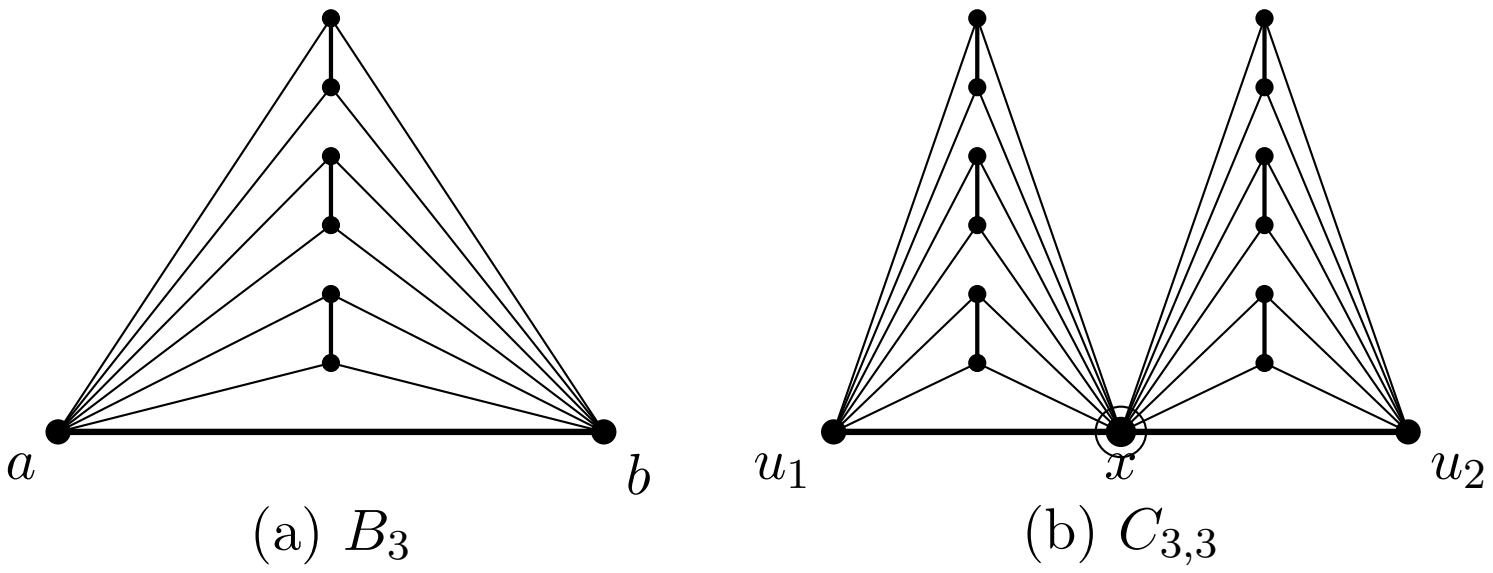

Figure~\ref{fig:book} shows both the single book and the one-vertex
union used later for even maximum degrees.

\begin{prop}\label{prop:book}
For every $m\ge1$, the graph $B_m$ is planar and has minimum degree
three and maximum degree $D=2m+1$. Its minimum edge curvature is
$-1/3+5/D$.
\end{prop}

\begin{proof}
The graph is obtained by identifying one edge from each of $m$ copies
of $K_4$. For an explicit planar drawing, place $a=(-1,0)$, $b=(1,0)$,
$u_i=(0,2i-1)$, and $v_i=(0,2i)$. Draw every edge as a straight segment.
The edges incident with $a$ lie in the left half-plane and meet only
at $a$; the analogous statement holds on the right for $b$.
The pair edges join consecutive points on the vertical axis.
There are no crossings. The degree statements follow from the definition.

The edge curvatures are
\begin{equation}\label{eq:bookcurv}
 \begin{split}
 \kk(a,b)=1+\frac1D,\qquad
 \kk(u_i,v_i)&=\frac43,\\
 \kk(a,u_i)=\kk(a,v_i)=\kk(b,u_i)=\kk(b,v_i)
                  &=-\frac13+\frac5D.
 \end{split}
\end{equation}

If two adjacent vertices have the same neighbours outside the pair and
have common degree $d$, formula~\eqref{eq:variational} gives curvature
$(d+1)/d$. This proves the first two formulas in~\eqref{eq:bookcurv}.

For an edge $au_1$, normalize an integer-valued admissible function by
$f(a)=0$, $f(u_1)=1$. Write $b_0=f(b)$ and $t=f(v_1)$, both of which
belong to $\{0,1\}$. Formula~\eqref{eq:variational} minimizes
\begin{equation*}
 1+\frac{1+b_0+t+\sum_{i=2}^m(f(u_i)+f(v_i))}{D}
           -\frac{b_0+t}{3}.
\end{equation*}
When $b_0=0$, each of $f(u_i)$ and $f(v_i)$ is at least $-1$.
Since $1/D-1/3\le0$, the expression is at least its value with
$t=1$ and $f(u_i)=f(v_i)=-1$ for every $i\ge2$, namely $5/D-1/3$.
These values define an admissible function and attain the bound.
When $b_0=1$, every term in the sum is nonnegative. The expression is
at least its value with $t=1$ and all these terms zero, namely
$1/3+3/D$. This is no smaller than $5/D-1/3$ because $D\ge3$.
The symmetry of $B_m$ proves the remaining formulas.
\end{proof}

For $0<\eta\le1$, choose the largest odd integer $D\le15/\eta$ and
put $m=(D-1)/2$. Then $D>15/\eta-2\ge13/\eta$ and
Proposition~\ref{prop:book} shows that $B_m$ satisfies~\eqref{eq:hypcurv}.
Thus the reciprocal-gap term in Theorem~\ref{thm:main} is necessary
even when $\eg=0$. The same family proves failure of a uniform bound
at the endpoint.

\begin{proof}[Proof of Theorem~\ref{thm:threshold}]
If $c>-1/3$, set $\eta=\min\{1,1+3c\}>0$. The inequality
$\kk\ge c$ implies~\eqref{eq:hypcurv}, so
Theorem~\ref{thm:main} gives a bound depending only on $\eg$ and $c$.
If $c\le-1/3$, Proposition~\ref{prop:book} gives finite connected
planar graphs of minimum degree three, unbounded maximum degree,
and curvature strictly greater than $-1/3$ on every edge. They
belong to the class for every $\eg\ge0$, proving the converse and
the endpoint assertion.
\end{proof}

\subsection{The genus term and the minimum-degree hypothesis}

We first compute the curvature of complete bipartite graphs.

\begin{lem}\label{lem:bipcurv}
For $2\le a\le b$, every edge of $K_{a,b}$ has curvature $2/b$.
\end{lem}

\begin{proof}
Let $xy$ be an edge, with $d(x)=b$ and $d(y)=a$. Normalize an admissible
function by $f(x)=0$, $f(y)=1$, and set
$r=\min\{f(v):v\in N(x)\setminus\{y\}\}\in[-1,1]$.
Every vertex of $N(y)\setminus\{x\}$ has value at most $r+1$.
Consequently
\[Lf(x)-Lf(y) \ge1+\frac{1+(b-1)r}{b}-\frac{(a-1)(r+1)}{a} =\frac1a+\frac1b+r\left(\frac1a-\frac1b\right) \ge\frac2b.\]
Equality is obtained by assigning value $-1$ to
$N(x)\setminus\{y\}$ and value $0$ to $N(y)\setminus\{x\}$.
\end{proof}

Ringel's orientable genus formula \cite{Ringel} gives
\[g(K_{3,m})=\left\lceil\frac{m-2}{4}\right\rceil.\]
In particular, for every integer $g\ge1$, the graph $K_{3,4g+2}$
embeds in an orientable surface of genus $g$, has minimum degree three,
maximum degree $4g+2$, and positive curvature $2/(4g+2)$.
These examples show that the leading Euler-genus coefficient cannot
be smaller than $2$, even within the positive-curvature class.

\begin{proof}[Proof of the remaining assertions in Theorem~\ref{thm:main}]
The degree estimate proved in Section~\ref{sec:proof} gives the upper
bounds for $F(\eg,\eta)$; since degrees are integers, the strict bounds
also hold for their supremum.
The graphs $B_m$ chosen above give $F(\eg,\eta)\ge13/\eta$ for every
$\eg\ge0$. For $\eg\ge2$, set $g=\floor{\eg/2}\ge1$. The graph
$K_{3,4g+2}$ has Euler genus at most $2g\le\eg$ and maximum degree
$4g+2\ge2\eg$. Therefore
\[F(\eg,\eta)\ge\max\{2\eg,13/\eta\} \ge\eg+\eta^{-1}.\]
For $\eg=0,1$, the lower bound $13/\eta$ alone implies the claimed
inequality because $\eta\le1$.
The preceding lower bound and $F(\eg,\eta)<8\eg+330\eta^{-1}$
give $F(\eg,\eta)=\Theta(\eg+\eta^{-1})$ with absolute constants.
For $\eg\ge2$, the same complete bipartite examples give
$F(\eg,\eta)\ge2\eg$. Dividing the second degree estimate by $\eg$
yields
\[2\le\frac{F(\eg,\eta)}{\eg} <2+\frac{74}{\sqrt{\eg\eta}}+\frac{2704}{\eg\eta}.\]
The claimed convergence follows whenever $\eg\eta\to\infty$.
The corresponding leading coefficient for orientable genus $g$ is
$4$, not $2$.
\end{proof}

The minimum-degree-three hypothesis cannot be replaced by minimum
degree two: $K_{2,m}$ is planar, has maximum degree $m$, and has
positive curvature $2/m$ on every edge by Lemma~\ref{lem:bipcurv}.
Thus even a positivity assumption does not repair this weakening.

\section{Neighbourhood structure at the critical curvature}\label{sec:endpoint}

At the endpoint $-1/3$, degrees need not be bounded, but the
neighbourhood of a high-degree vertex still has a restricted form.

\begin{thm}\label{thm:endpoint}
Let $G$ be a simple locally finite graph and let $x\in V(G)$ have
degree $D\ge960$. Suppose that $H_x$ has Euler genus at most $\eg$,
that $d_G(y)\ge3$ for every $y\in N_G(x)$, and that
$\kk_G(x,y)\ge-1/3$ for every such $y$.
Put $A=N_G(x)$, write $d_A(z)=\abs{N_G(z)\cap A}$, and let
\[U=\{z\ne x:d_A(z)\ge D/48\}.\]
Then
\begin{equation}\label{eq:endpointU}
                    \abs U\le\frac{736}{3}+\frac{1184\eg}{3D}.
\end{equation}
There is a set $E_x\subseteq A$ with $\abs{E_x}<1162+11\eg$ such that
every $y\in A\setminus E_x$ satisfies
\begin{equation}\label{eq:endpointgood}
                    d_G(y)=3,\qquad \abs{N_G(y)\cap U}=1.
\end{equation}
\end{thm}

\begin{proof}[Proof of Theorem~\ref{thm:endpoint}]
Set $h=D/48\ge20$ and define $Z$ by~\eqref{eq:UZ}, with $U$ as in
the theorem. Lemma~\ref{lem:high} immediately gives
\eqref{eq:endpointU} and
\begin{equation}\label{eq:endpointoutside}
                 \abs{A\setminus Z}\le3\abs U+2\eg.
\end{equation}
Let
\[Q=\{y\in Z:d_G(y)\ge4\ \text{or}\ \abs{N_G(y)\cap U}=0\}.\]
The vertices of $Z\setminus Q$ satisfy~\eqref{eq:endpointgood}.
For $y\in Q$, put
\[R_y=N(y)\setminus(U\cup\{x\}),\qquad C_y=(\Gamma(R_y)\cap A)\setminus\{y\},\qquad c_y=d_A(y).\]
If $d(y)\ge4$, then $\abs{R_y}\ge d(y)-2\ge d(y)/2$.
If $y$ has no neighbour in $U$, then
$\abs{R_y}=d(y)-1\ge d(y)/2$ as well. In both cases, $R_y$ is
nonempty. Lemma~\ref{lem:curv}, with $\kk(x,y)\ge-1/3$, gives
\[\abs{C_y}\ge\frac{D\abs{R_y}}{d(y)}-2c_y-2-\frac D3 \ge\frac D6-2c_y-2.\]
Thus, by~\eqref{eq:sumc}, the number $M_Q=\sum_{y\in Q}\abs{C_y}$
satisfies
\[M_Q\ge\left(\frac D6-2\right)\abs Q-8D-12\eg.\]
Every pair counted by $M_Q$ has a witness in $R_y$ and therefore
outside $U\cup\{x\}$. Apply Lemma~\ref{lem:random} with $Q$ in
place of its set $Z$ to obtain
\[\left(\frac D6-2-\frac32eh\right)\abs Q <(8+9e)D+(12+9e)\eg+9e\eg h.\]
Since $D\ge960$ and $e<11/4$, the coefficient on the left is
\[D\left(\frac16-\frac e{32}\right)-2 >\frac{31D}{384}-2>\frac D{13}.\]
Consequently
\begin{equation}\label{eq:endpointQ}
       \abs Q<\frac{1703}{4}+\frac{1911\eg}{4D}+\frac{429\eg}{64}.
\end{equation}
The vertices failing~\eqref{eq:endpointgood} lie in
$(A\setminus Z)\cup Q$. Combining~\eqref{eq:endpointU},
\eqref{eq:endpointoutside}, and~\eqref{eq:endpointQ}, their number is
less than
\[\frac{4647}{4}+\frac{557\eg}{64}+\frac{6647\eg}{4D} \le\frac{4647}{4} +\left(\frac{557}{64}+\frac{6647}{3840}\right)\eg <1162+11\eg.\]
This proves the theorem. In particular, the proof only uses the
curvature lower bound on the edges incident with $x$.
\end{proof}

For fixed $\eg$, Theorem~\ref{thm:endpoint} implies that the proportion
of degree-three vertices in $N(x)$ tends to one as $d(x)\to\infty$.
It also rules out unbounded degrees at this endpoint if all the
neighbours of the high-degree vertex have degree at least four.
Indeed, then every neighbour fails~\eqref{eq:endpointgood}, so
$d(x)<1162+11\eg$; the case $d(x)<960$ satisfies the same bound.
To get a sharper result in the planar case, we still have to understand
the third neighbour of each of these degree-three vertices. We do
this in the next section.

The linear dependence on $\eg$ in the number of exceptions cannot
be replaced by $o(\eg)$ uniformly. Indeed, for $K_{3,4g+2}$ with
$g\ge240$, choose $x$ in the part of size three and put $\eg=2g$.
Then $D=4g+2=2\eg+2$, the set $U$ consists of the other two
vertices in that part, and every $y\in A$ has two neighbours in $U$.
All $D$ neighbours therefore fail~\eqref{eq:endpointgood}, despite
strictly positive curvature. This does not assert optimal numerical
constants in Theorem~\ref{thm:endpoint}.

\section{The sharp planar bound}\label{sec:planar}

Theorem~\ref{thm:endpoint} reduces the problem to  degree-three neighbours as the main case;  planarity restricts their third neighbours:  outside a bounded exceptional set, these degree-three neighbours either occur in pairs with a common high-incidence neighbour, or satisfy a stronger curvature upper bound.

\begin{lem}\label{lem:threepotential}
Suppose that $N(y)=\{x,u,w\}$, and put $A=N(x)$ and $D=d(x)$.
Then
\begin{equation*}
 \kk(x,y)\le-\frac13+
 \frac{2+2\mathbf1_{\{w\in A\}}+\mathbf1_{\{u\in A\}}
       +\abs{(N(w)\cap A)\setminus\{y,u\}}}{D}.
\end{equation*}
The degrees and neighbourhoods here are those of the ambient graph.
\end{lem}

\begin{proof}
Set $B_0=A\setminus(N(y)\cup N(w))$. Take $f=1$ on $\{y,w\}$,
$f=-1$ on $B_0$, and $f=0$ elsewhere. The sets are disjoint:
$y\in N(w)$ and $w\in N(y)$. No edge joins $B_0$ to either $y$ or
$w$, so $f$ is $1$-Lipschitz on the whole graph. Also $f(x)=0$,
$f(y)=1$, and $Lf(y)=-2/3$.

Write $r=\abs{(N(w)\cap A)\setminus\{y,u\}}$.
The set $A\cap(N(y)\cup N(w))$ consists of $y$, the vertex $w$
if $w\in A$, the vertex $u$ if $u\in A$, and the $r$ remaining
vertices. Therefore
\[\abs{B_0}=D-1-\mathbf1_{\{w\in A\}} -\mathbf1_{\{u\in A\}}-r.\]
It follows that
\[Lf(x)=\frac{1+\mathbf1_{\{w\in A\}}-\abs{B_0}}{D} =-1+\frac{2+2\mathbf1_{\{w\in A\}} +\mathbf1_{\{u\in A\}}+r}{D}.\]
Now use~\eqref{eq:variational}. Keeping the intersection in this
count is what gives the constant $5$ below.
\end{proof}

The next lemma isolates the planar part of the argument.

\begin{lem}\label{lem:planarpruning}
Suppose that $H_x$ is planar, put $A=N_G(x)$, and let
$U\subseteq B_2(x)\setminus\{x\}$ be finite. Let $Y\subseteq A\setminus U$
be such that every $y\in Y$ has degree three and exactly one neighbour
in $U$. Put $E=A\setminus Y$, $u_0=\abs U$, and $e_0=\abs E$.
There is a set $R\subseteq A$ containing $E$, with
\begin{equation*}
                         \abs R\le12u_0+7e_0,
\end{equation*}
such that every $y\in A\setminus R$, written as
$N_G(y)=\{x,u,w\}$ with $u\in U$, is of one of the following types:
\begin{enumerate}[label=\textup{(\roman*)},leftmargin=2em]
\item $w\in A\setminus R$ and $N_G(w)=\{x,u,y\}$;
\item $w\notin A\cup U\cup\{x\}$ and
      $\abs{(N_G(w)\cap A)\setminus\{y,u\}}\le1$.
\end{enumerate}
The vertices of type \textup{(i)} split into disjoint pairs $\{y,w\}$.
\end{lem}

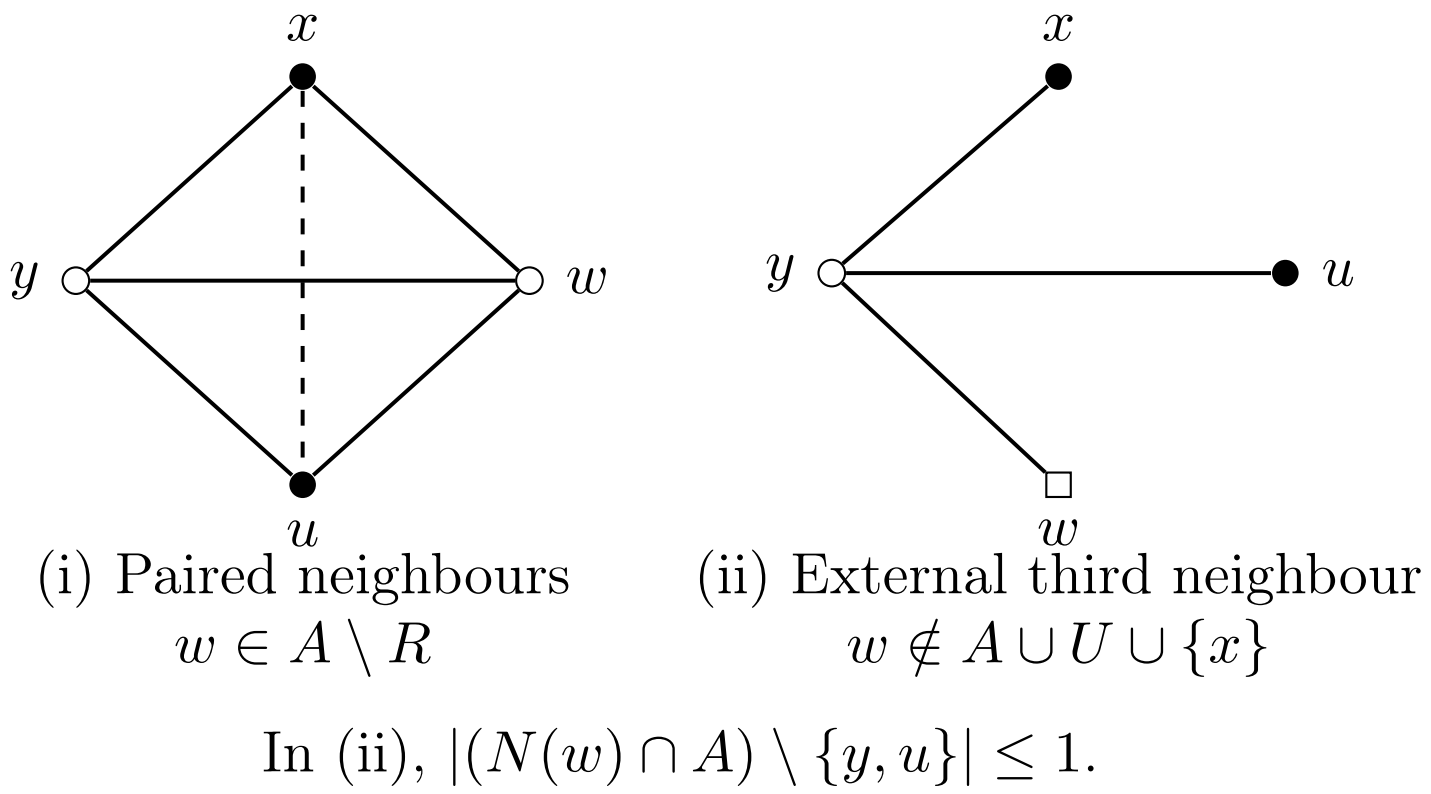
\begin{figure}[htbp]
\centering
\begin{tikzpicture}[x=1cm,y=1cm,font=\small,
  main/.style={circle,fill=black,inner sep=0pt,minimum size=5pt},
  leaf/.style={circle,draw,fill=white,inner sep=0pt,minimum size=5pt},
  outside/.style={rectangle,draw,fill=white,inner sep=0pt,minimum size=4.6pt},
  edge/.style={line width=.75pt}]
  \begin{scope}
    \node[main,label=above:$x$](x)at(1.5,2.7){};
    \node[main,label=below:$u$](u)at(1.5,0){};
    \node[leaf,label=left:$y$](y)at(0,1.35){};
    \node[leaf,label=right:$w$](w)at(3,1.35){};
    \draw[edge](x)--(y)--(u)--(w)--(x) (y)--(w);
    \draw[edge,dashed](x)--(u);
    \node[align=center]at(1.5,-.85){(i) Paired neighbours\\$w\in A\setminus R$};
  \end{scope}
  \begin{scope}[xshift=5cm]
    \node[main,label=above:$x$](x)at(1.5,2.7){};
    \node[main,label=right:$u$](u)at(3,1.4){};
    \node[leaf,label=left:$y$](y)at(0,1.4){};
    \node[outside,label=below:$w$](w)at(1.5,0){};
    \draw[edge](x)--(y)--(u) (y)--(w);
    \node[align=center]at(1.5,-.85){(ii) External third neighbour\\$w\notin A\cup U\cup\{x\}$};
    
  \end{scope}
  \node[align=center,font=\small] at(4,-1.8){In (ii), $|(N(w)\cap A)\setminus\{y,u\}|\le 1$.};
\end{tikzpicture}
\caption{The two surviving types in the planar pruning lemma. In (i), $N(y)=\{x,u,w\}$ and $N(w)=\{x,u,y\}$; the dashed edge $xu$ is present exactly when $u\in A$, in which case the four vertices form a $K_4$ page. In (ii), only the three required edges incident with $y$ are shown; $w$ can have at most one additional neighbour in $A$ other than $y,u$.
The hub $u\in U$ need not belong to $A$ in either type.}
\label{fig:planar-pruning}
\end{figure}

\begin{proof}
Write $N(y)=\{x,u(y),w(y)\}$ for $y\in Y$, where $u(y)\in U$.
The uniqueness of $u(y)$ gives $w(y)\notin U$.
Put $B=U\cup E$ and $b=\abs B\le u_0+e_0$.
We inspect the possible positions of $w(y)$.

First suppose that $w(y)\in E$. Retain the three edges from each
such $y$ to $x,u(y),w(y)$. This gives a simple bipartite planar graph
with the selected vertices on one side and $B\cup\{x\}$ on the
other. If there are $s>0$ selected vertices, Euler's inequality gives
$3s\le2(s+b+1)-4$, and hence $s\le2b$. The same bound holds if
$s=0$. Discard these vertices.

Next suppose that $w(y)\in Y$. Since each vertex of $Y$ has only one
neighbour outside $U\cup\{x\}$, the edges of $G[Y]$ form a matching.
Consider a matching edge $yz$ whose two hubs $u(y),u(z)$ are different.
Contract each such edge, retain $x$ and $U$ as singleton vertices,
and keep only the edges between the contracted vertices and
$U\cup\{x\}$. Each contracted vertex has at least three distinct
neighbours. The branch sets are disjoint and avoid $x$ and $U$, so
the resulting bipartite graph is planar. Euler's inequality bounds
the number of these pairs by $2u_0$. Discard their at most $4u_0$
vertices. Every remaining matching edge joins two vertices with the
same hub, and therefore has the form in \textup{(i)}.

It remains to consider third neighbours outside $A\cup U\cup\{x\}$.
Let $W$ be the set of all such vertices and, for $w\in W$, put
\[T_w=\{y\in Y:w(y)=w\},\qquad S_w=\{u(y):y\in T_w\}\cup(N(w)\cap B).\]
Each $T_w$ is nonempty. Also $N(w)\cap Y=T_w$: if $w$ is adjacent
to a vertex of $Y$, it must be its third neighbour, since $w$ is
neither $x$ nor a member of $U$.

The stars with vertex sets $\{w\}\cup T_w$, for $w\in W$, are
pairwise disjoint and avoid $B\cup\{x\}$. Call $w$ bad if
$\abs{S_w}\ge2$, and write $W_b$ for these bad vertices.
Contract the star of each bad vertex. Its branch set is adjacent
to $x$ and to every member of $S_w$. After deleting all other edges,
we again have a simple bipartite planar graph with at least three
neighbours at each contracted vertex. Hence $\abs{W_b}\le2b$.

We need to bound the number of leaves in these bad stars, not just
the number of stars. Return to the original graph and retain the
edges between $\bigcup_{w\in W_b}T_w$ and
$U\cup W_b\cup\{x\}$. Every retained leaf has three distinct
neighbours across this bipartition. Euler's inequality gives
\[\left|\bigcup_{w\in W_b}T_w\right| \le2(u_0+\abs{W_b})\le2u_0+4b.\]
Discard these leaves as well.

For a remaining $w\in W\setminus W_b$, the nonempty set $S_w$ is a
singleton, say $\{u\}$. All vertices of $T_w$ have this same hub,
and $N(w)\cap B\subseteq\{u\}$. There are at most two vertices in
$T_w$: three would give a $K_{3,3}$ subgraph with other part
$\{x,u,w\}$. Since $A=Y\cup E$ and $E\subseteq B$, we obtain
\[N(w)\cap A\subseteq T_w\cup\{u\}.\]
Thus each remaining leaf of this star has type \textup{(ii)}.

Let $R$ consist of $E$ and all the vertices discarded above. Then
\[\abs R\le e_0+2b+4u_0+(2u_0+4b) =e_0+6u_0+6b\le12u_0+7e_0.\]
The surviving internal matching edges keep both endpoints, so their
pairs are disjoint as claimed. Every edge and branch set used in
the argument lies in $H_x$.
\end{proof}

\begin{thm}\label{thm:planarstructure}
Let $x$ have degree $D\ge960$ in a simple locally finite graph $G$.
Suppose that $H_x$ is planar and that, for every $y\in N_G(x)$,
\[
d_G(y)\ge3
\qquad\text{and}\qquad
\kk_G(x,y)\ge-\frac13.
\]
Then all but at most $11067$ vertices $y\in N_G(x)$ satisfy
\begin{equation}\label{eq:planarcertificate}
\kk_G(x,y)\le-\frac13+\frac5D.
\end{equation}

Assume in addition that
\[
\kk_G(x,y)\ge-\frac{1-\eta}{3}
\qquad\text{for every }y\in N_G(x),
\]
where $0<\eta\le1$ and $\eta D>12$.
Then, outside a set of at most $11067$ vertices, $N_G(x)$ splits
into disjoint pairs $\{y,z\}$ satisfying
\begin{equation}\label{eq:pages}
N_G(y)=\{x,u,z\},\qquad N_G(z)=\{x,u,y\},
\end{equation}
where $u\in N_G(x)\cap U$ and $U$ is as in
Theorem~\ref{thm:endpoint}. There are at most $245$ possible choices
for $u$.
\end{thm}

\begin{proof}[Proof of Theorem~\ref{thm:planarstructure}]
Apply Theorem~\ref{thm:endpoint} with $\eg=0$. Its set $U$ has
$\abs U\le\floor{736/3}=245$. Let $E$ be the set of neighbours
failing~\eqref{eq:endpointgood}; then $\abs E\le1161$.
Put $Y=A\setminus E$. Every vertex of $Y$ has degree three, whereas
each vertex of $U$ has degree at least $D/48\ge20$. Thus $Y\cap U$
is empty, and Lemma~\ref{lem:planarpruning} applies. It leaves at most
\[12\cdot245+7\cdot1161=11067\]
exceptions.

For type \textup{(i)}, Lemma~\ref{lem:threepotential} gives
\[\kk(x,y)\le-\frac13+ \frac{4+\mathbf1_{\{u\in A\}}}{D}.\]
For type \textup{(ii)}, it gives
\[\kk(x,y)\le-\frac13+ \frac{3+\mathbf1_{\{u\in A\}}}{D}.\]
Both are at most $-1/3+5/D$. Moreover, type \textup{(ii)} and type
\textup{(i)} with $u\notin A$ give an upper bound of $-1/3+4/D$.
If the incident lower bound is $-1/3+\eta/3$ and $\eta D>12$, these
possibilities are excluded. Only the pairs in~\eqref{eq:pages} remain.
Their hubs belong to $U\cap A$, of which there are at most $245$.
\end{proof}

Each pair in~\eqref{eq:pages} is a $K_4$ page along $xu$; this does
not classify the entire graph. The condition $\eta D>12$ is needed
only to exclude type~\textup{(ii)} and type~\textup{(i)} with
$u\notin A$ by the upper bound $-1/3+4/D$. The degree estimate below
uses only the common bound~\eqref{eq:planarcertificate} and does not
require identifying the surviving pages.

\subsection{Examples with even maximum degree}

The books $B_m$ have odd maximum degree. To fill the gaps, take two
books and identify one endpoint of their distinguished edges. Call
the resulting graph $C_{m_1,m_2}$, where $m_1,m_2\ge1$; the right
panel of Figure~\ref{fig:book} shows the balanced example $C_{3,3}$.
Let $x$ be the identified vertex and $u_1,u_2$ the other endpoints.
Write
\[d_i=2m_i+1,\qquad D=d_1+d_2.\]
Thus $d(x)=D$, $d(u_i)=d_i$, and all remaining vertices have degree
three. The two books can be drawn in disjoint discs meeting only at
$x$, so $C_{m_1,m_2}$ is planar.

\begin{prop}\label{prop:doublebook}
If $d_i\ge D/3+2$ for $i=1,2$, the minimum edge curvature of
$C_{m_1,m_2}$ is exactly $-1/3+5/D$.
\end{prop}

\begin{proof}
For a paired edge $yz$ in the $i$th book, we compute
\begin{align}
 \kk(x,y)=\kk(x,z)
   &=\min\left\{-\frac13+\frac5D,
                   -\frac23+\frac{d_i+3}{D}\right\},\label{eq:doubleleaf}\\
 \kk(x,u_i)&=-1+\frac{2d_i}{D}+\frac1{d_i},\label{eq:doublespine}\\
 \kk(u_i,y)=\kk(u_i,z)&=-\frac13+\frac5{d_i},\label{eq:doubleinner}\\
 \kk(y,z)&=\frac43.\label{eq:doublepair}
\end{align}
For $xy$, use an integer-valued minimizer with $f(x)=0$, $f(y)=1$,
and put $a=f(u_i)$, $b=f(z)$. Both $a,b$ lie in $\{0,1\}$.
If $a=0$, all other neighbours of $x$ can be assigned $-1$ at once.
This minimizes their contribution. The objective is then
\[\frac{4+b}{D}-\frac b3.\]
It is minimized at $b=1$, with value $-1/3+5/D$.
If $a=1$, the other leaves in the $i$th book must be nonnegative,
and may all be set to zero. Every vertex of the other book except
$x$ may be set to $-1$. The objective becomes
\[-\frac{1+b}{3}+\frac{d_i+2+b}{D},\]
again minimized at $b=1$. These assignments are Lipschitz: the only
edges between the two books pass through $x$, and each paired edge
has equal endpoint values unless it is $yz$. They give the two
values in~\eqref{eq:doubleleaf}, and the preceding lower bounds on
each variable show that no smaller value is possible.

For $xu_i$, normalize $f(x)=0$, $f(u_i)=1$. The $d_i-1$ common
neighbours have values in $[0,1]$, each with objective coefficient
$1/D-1/d_i<0$. All $D-d_i$ other neighbours of $x$ have values at
least $-1$ and positive coefficient. Set the former values to $1$
and the latter to $-1$. This is feasible and minimizes the objective,
giving~\eqref{eq:doublespine}.

For $u_i y$, neither endpoint degree nor any distance within its
book changes on attaching the second book at $x$. A Lipschitz
function on the first book extends to the second by the constant
value $f(x)$. Thus its curvature is the same as in $B_{m_i}$, which
proves~\eqref{eq:doubleinner}. The paired vertices are adjacent
twins of degree three, giving~\eqref{eq:doublepair}.

Put $q=-1/3+5/D$. Under the stated assumption,
\[\left(-\frac23+\frac{d_i+3}{D}\right)-q =-\frac13+\frac{d_i-2}{D}\ge0.\]
For the spine edges,
\[D\bigl(\kk(x,u_i)-q\bigr) =2d_i-\frac{2D}{3}+\frac D{d_i}-5 \ge\frac D{d_i}-1\ge0.\]
The remaining edges also have curvature at least $q$, since
$d_i\le D$ and $D\ge6$. Equation~\eqref{eq:doubleleaf} gives equality.
\end{proof}

For every even integer $D\ge20$, choose odd $d_1,d_2$ with sum $D$
as follows:
\[(d_1,d_2)= \begin{cases} (D/2,D/2),&D\equiv2\pmod4,\\ (D/2-1,D/2+1),&D\equiv0\pmod4. \end{cases}\]
Then $d_i\ge D/2-1\ge D/3+2$. Taking $m_i=(d_i-1)/2$ gives a
finite connected planar graph of minimum degree three, maximum
degree $D$, and, by Proposition~\ref{prop:doublebook}, minimum
curvature $-1/3+5/D$.
Together with $B_m$, this realizes every integer $D\ge20$.

\begin{proof}[Proof of Theorem~\ref{thm:planar}]
First let $G$ be any locally finite planar graph with minimum degree
at least three satisfying~\eqref{eq:hypcurv}. Fix $x\in V(G)$ and
write $D=d_G(x)$. If $D>12000$, then $H_x$ is planar and
Theorem~\ref{thm:planarstructure} leaves a neighbour $y$ with
$\kk(x,y)\le-1/3+5/D$, since $D>11067$. Comparison with the assumed
lower bound gives $\eta/3\le5/D$, or $D\le15/\eta$.
Applying this at every vertex yields the technical estimate
\[\Delta(G)\le\max\{12000,15/\eta\}.\]
If $0<\eta\le1/800$, then $15/\eta\ge12000$, so every graph in the
definition of $F(0,\eta)$ has maximum degree at most
$\floor{15/\eta}$.

Conversely, put $D=\floor{15/\eta}\ge12000$. Choose the preceding
example of maximum degree $D$, using one book if $D$ is odd and
two if it is even. Its minimum curvature satisfies
\[-\frac13+\frac5D \ge-\frac13+\frac\eta3.\]
It is therefore admissible for $F(0,\eta)$, proving equality.
\end{proof}

The two-book examples have a cut vertex, while each individual book
is $2$-connected. Hence these are genuinely different extremal
constructions. The local conclusion in Theorem~\ref{thm:planarstructure}
allows both: it asks for pages along several edges through $x$.

\par\medskip
\noindent\textbf{Acknowledgements.}
S. Bai is supported by NSFC grant No.~12301434. 
S. Liu is supported by  the Scientific Research Innovation Capability Support Project for
Young Faculty SRICSPYF-ZY2025160 and the  NSFC grant No. 12431004.
 Xing Peng is supported by NSFC grant No. 12471319.

\section*{Declaration of AI-assisted work}
During the preparation of this manuscript, the authors
used ChatGPT to assist in reformulating the
original proof of Lemma~\ref{lem:random} into a probabilistic argument
based on random vertex colouring and star contractions.

\bibliographystyle{plain}      
\bibliography{references}

\end{document}